\documentclass[11pt, a4paper, leqno]{amsart}
\usepackage{amsmath}
\usepackage{amssymb}
\usepackage{lmodern}
\usepackage{mathrsfs}
\usepackage{amsthm}
\usepackage{microtype}
\usepackage{enumitem}
\usepackage{xcolor}
\usepackage{microtype}
\usepackage{comment}
\usepackage{todonotes}
\renewcommand{\todo}[1]{\relax}
\usepackage{mathtools}
\usepackage[hidelinks]{hyperref}

\theoremstyle{definition}
\newtheorem{definition}{Definition}[section]
\newtheorem{theorem}[definition]{Theorem}
\newtheorem{corollary}[definition]{Corollary}

\newtheorem{proposition}[definition]{Proposition}
\newtheorem{question}[definition]{Question}
\newtheorem{fact}[definition]{Fact}

\newtheorem{conjecture}[definition]{Conjecture}

\newcommand{\cL}{\mathcal L}
\newcommand{\WF}{\mathsf{Q}^\text{WF}}
\newcommand{\sln}{\mathcal L^{\text{s},n}}

\newcommand{\crit}{\text{crit}}

\newcommand{\rk}{\text{rk}}

\newcommand{\ZF}{\text{ZF}}
\newcommand{\DC}{\text{DC}}

\begin{document}
\title[LCA via compactness in ZF]{Characterising large cardinals\\ via compactness in ZF}
\author{Hope Duncan}
\address[H.~Duncan]{School of Mathematics, University of Leeds, Leeds, LS2~9JT, UK}
\email{mmhid@leeds.ac.uk}
\author{Asaf Karagila}
\address[A.~Karagila]{School of Mathematics, University of Leeds, Leeds, LS2~9JT, UK}
\email{karagila@math.huji.ac.il}
\author{Jonathan Osinski}
\address[J.~Osinski]{The Czech Academy of Sciences, Institute of Computer Science, Pod Vodárenskou věží 2,
	182 07 Prague, Czech Republic}
\email{osinski@cs.cas.cz}
\date{16 December, 2026}
\begin{abstract}
	We study characterisations of large cardinals by compactness properties of strong logics in ZF without the axiom of choice. We consider known ZFC-characterisations of measurable, strong, and extendible cardinals, as well as of Vopěnka's Principle and study whether they carry over to ZF. We show that some characterisations of measurable and extendible cardinals indeed transfer. Contrastingly, we use these results to derive that, relative to consistency of choiceless large cardinals, Makowsky's theorem connecting Vopěnka's Principle to compactness is not provable in ZF. Moreover, for other ZFC-characterisations of measurable and extendible cardinals, as well as of strong cardinals, it stays open whether they transfer. We argue that this highlights interesting open problems about large cardinals and about definability of natural set-theoretic properties in the logics considered in the ZF setting.
\end{abstract}
\maketitle

	\section{Introduction}
	In ZFC, large cardinals usually have several equivalent characterisations. Most famously, large cardinal axioms can be formulated as statements about the existence of certain elementary embeddings, and, equivalently, about the existence of specific ultrafilters (or extenders). However, in ZF, these statements may fail to be equivalent. For instance, while, in ZF, $\omega_1$ may be measurable in the sense that there may be an $\omega_1$-complete non-principal ultrafilter over $\omega_1$, it can never be the critical point of a non-trivial elementary embedding $j: V_{\omega_1 + 1} \to M$ where $M$ is transitive.

	A third type of property that, in ZFC, often characterises large cardinals are compactness properties of extensions of first-order logic. For instance, a classical theorem by Magidor \cite{mag1971} shows that \emph{extendibility} of a cardinal $\kappa$ can be characterised by \emph{$\kappa$-compactness} of infinitary second-order logic $\cL^2_{\kappa \kappa}$. Here, a logic $\cL$ is $\kappa$-compact if every $\cL$-theory $T$ is satisfiable, given all its ${<}\kappa$-sized subsets are satisfiable. Moreover, the large cardinal axiom schema \emph{Vopěnka's Principle} (VP) holds if and only if all logics are $\kappa$-compact for some cardinal $\kappa$ by a theorem of Makowsky \cite{mak1985}. Many more equivalences between logical compactness properties and large cardinal axioms are known (see, e.g., the introduction of \cite{osinski2026compactness} for an overview).

        In this article we will consider how some of these connections between large cardinals and compactness transfer to ZF. In particular, we study the impact of dropping the axiom of choice for the equivalence between the elementary embedding and the compactness characterisation of large cardinals. This can be seen as a follow up to the work of Hayut and Karagila \cite{hayut2020critical} which studied elementary embeddings versions of large cardinals in ZF.

        Our main results are that some of the ZFC-equivalences between the elementary embedding formulation and the compactness formulation of large cardinal axioms in fact do transfer to the ZF setting for \emph{measurable}\footnote{In the form of \emph{critical} cardinals.} and \emph{extendible} cardinals. However, for other compactness characterisations of measurable and extendible cardinals, as well as for \emph{strong} cardinals, it remains open whether they transfer. Still, in these cases the compactness properties imply some weak ZF-versions of extendibility and strongness. For Makowsky's theorem characterising Vopěnka's Principle in ZFC, we show that the equivalence is not provable in ZF, assuming consistency of choiceless large cardinals. We argue how the open cases of transfer highlight interesting open questions about the ZF-versions of the considered large cardinals. Additionally, we connect these open questions to the problem of whether natural set-theoretic properties are, assuming ZF without choice, definable in the logics considered.

	We will proceed as follows. In Section \ref{sec:definitions} we state ZF-definitions of the large cardinals we study, as well as of the logics we will consider and some of their properties. Note that this includes our suggestion for a  ZF-definition of $\kappa$-compactness of a logic for a cardinal $\kappa$. In Section \ref{sec:critical} we study \emph{fully critical} cardinals, i.e., a strong ZF-formulation of the elementary embedding version of measurability and their connection to \emph{chain compactness} of the infinitary well-foundedness logics $\cL_{\kappa \omega}(\WF)$ and $\cL_{\kappa \kappa}(\WF)$. In Section \ref{sec:extendible}, we study the connection of extendible cardinals to both chain compactness and $\kappa$-compactness of infinitary second-order logics $\cL^2_{\kappa \lambda}$. While $\kappa$-compactness gives extendibility, $\kappa$-chain compactness gives so-called \emph{weak} extendibility. We combine our results with a model given by Mohammd \cite{mohammd2026berkeley} to show that Makowsky's theorem fails in ZF. More precisely, we show equiconsistency of ZF plus VP plus the statement that second-order logic is not $\kappa$-compact for any $\kappa$ with the theory ZF plus the existence of unboundedly many \emph{rank-Berkeley} cardinals. By combining this with a characterisation of rank-Berkeleyness given by Osinski \cite{osinski2026compactness} we make some potential progress on the relation of extendible and weakly extendible cardinals in ZF by additionally deriving consistency of ZF plus VP plus the statement that second-order logic $\cL^2$ is \emph{chain compact for certain rank-types} while simultaneously not being $\kappa$-compact for any $\kappa$. In Section \ref{sec:strong}, we suggest two ZF-definitions of a \emph{strong} cardinal, we call \emph{strongly critical} and \emph{quasi strongly critical} cardinals, and show that a compactness property equivalent to strongness in ZFC is sandwiched by strong criticality and quasi strong criticality in ZF. Finally, in Section \ref{sec:open_questions} we consider \emph{sort logics} and highlight some open questions on their behaviour in ZF.

        \subsection*{Acknowledgements}
        This research was supported by UKRI Future Leaders Fellowship [MR/Y034058/1] and by Engineering and Physical Sciences Research Council [UKRI5109]. The third named author was supported by the Czech Science Foundation grant 25-16489S. No data are associated with this article. For the purpose of open access, the authors have applied a CC-BY licence to any Author Accepted Manuscript version arising from this submission.

	\section{Definitions}\label{sec:definitions}
	We work in ZF. We say that a cardinal $\kappa$ is \emph{fully critical} if for all ordinals $\alpha > \kappa$ there is some elementary $j: V_\alpha \to M$ where $\kappa = \crit(j)$ and $M$ is transitive (see \cite{hayut2020critical};\footnote{Hayut and Karagila define $\kappa$ to be a \emph{critical cardinal} to be the critical point of $j\colon V_{\kappa+1}\to M$. It is still open whether ZF proves that a critical cardinal is fully critical.} recall that $\crit(j)$ is the smallest ordinal moved by a non-trivial elementary embedding). It is \emph{extendible} if for every $\alpha > \kappa$ there is a $\beta$ and an elementary $j: V_\alpha \to V_\beta$ with $\crit(j) = \kappa$ and $j(\kappa) > \alpha$. It is \emph{weakly extendible} if for every $\alpha > \kappa$ there is a $\beta$ and an elementary $j: V_\alpha  \to V_\beta$ with $\crit(j) = \kappa$. It is \emph{rank-Berkeley} if for every $\alpha < \kappa < \zeta$ there is an elementary $j: V_\zeta \to V_\zeta$ with $\alpha < \crit(j) < \kappa$ and $j(\kappa) = \kappa$.

	For vocabularies $\tau$ and $\sigma$, a \emph{renaming} is an isomorphism of vocabularies $f: \tau \to \sigma$, i.e., a bijection which restricts to bijections of the respective subsets of relation, function, and constant symbols in $\tau$ and $\sigma$, all while respecting arities. If $f$ is a renaming and $A$ is a $\tau$-structure, then $A$ can be turned into a $\sigma$-structure $f(A)$ by letting $f(r)^{f(A)} = r^A$ for $r \in \tau$. Two sentences $\varphi \in \cL[\tau]$ and $\psi \in \cL[\sigma]$ are called \emph{equivalent up to renaming} if for all $\tau$-structures $A$:
	\[
	A \models \varphi \text{ if and only if } f(A) \models \psi.
	\]

	We write $\aleph^*(x)$ for the \emph{Lindenbaum number} of $x$, i.e., the smallest non-zero ordinal $\alpha$ such that there is no surjection $x \to \alpha$. We write $|x|$ to refer to the smallest cardinal in bijection to $x$, should such a cardinal exist. A theory $T \subseteq \cL$ is called \emph{$<{\kappa}$-satisfiable} if every $T_0 \subseteq T$ with $\aleph^*(T_0) \leq \kappa$ is satisfiable.\todo{AK: I've changed that to $\leq$, since in the AC context $\aleph^(X)=\kappa$ means that $|X|<\kappa$. JO: I added a footnote on the definition in the AC-setting.} We say that $\cL$ is \emph{$\kappa$-compact} if every ${<}\kappa$-satisfiable theory $T \subseteq \cL$ is satisfiable.\footnote{Note that in the AC-context, this definition is equivalent to the usual $\kappa$-compactness in which we deduce satisfiability of a theory from satisfiability of all its ${<} \kappa$-sized subsets.}
	It is \emph{$\kappa$-chain compact} if every theory $T \subseteq \cL$ is satisfiable, provided in can be written as an increasing union $T = \bigcup_{\alpha < \kappa} T_\alpha$ of satisfiable theories.

	For cardinals $\kappa$ and $\lambda$, we write $\cL_{\kappa \lambda}$ for the extension of first-order logic that allows conjunctions and disjunctions over sets of formulas $X$ of size $|X| < \kappa$ and over sets of variables $Y$ of size $|Y| < \lambda$. We denote second-order logic by $\cL^2$. We write $\cL(\WF)$ for the logic that adds to first-order logic the \emph{well-foundedness} quantifier with the semantics:
	$A \models \WF x y \varphi(x,y)$ if and only if $\{(a,b) \in A^2 \colon A \models \varphi(a,b) \}$ is well-founded.
	We similarly consider infinitary extensions like $\cL^2_{\kappa \lambda}$ and $\cL_{\kappa \lambda}(\WF)$.

	We fix the following basic sentences of $\cL_{\kappa \omega}$ and $\cL^2$.
	\begin{fact}\label{fact:infinitely_definable}
		Let $\kappa$ be a cardinal. Then for every $\alpha < \kappa$ there is a formula $\sigma_\alpha(x) \in \cL_{\kappa \omega}[\{\in\}]$ defining $\alpha$ in the sense that for every transitive $(M,\in)$ and every $a \in M$:
		\[
		(M, \in) \models \sigma_\alpha(a) \text{ if and only if } a = \alpha.
		\]
		\begin{proof}
                  Construct $\sigma_\alpha(x)$ recursively. If $\alpha = \emptyset$, let $\sigma_\emptyset(x) = \neg \exists y (y \in x)$. If $\alpha > 0$ and $\sigma_\beta$ were constructed for all $\beta < \alpha$, we let \[\sigma_\alpha(x) = \forall y\left(y \in x \leftrightarrow \bigvee_{\beta < \alpha} \sigma_\beta(y)\right).\qedhere\]
		\end{proof}
	\end{fact}
	Note that with AC, a similar argument shows that $\cL_{\kappa \omega}$ can define every set $x \in H_\kappa$, not just ordinals $\alpha < \kappa$. Given the definition of $\cL_{\kappa \omega}$, the argument, however, relies on well-orderability of the sets involved in defining the corresponding formula for $x$. It is thus not available in this form without choice. Moreover, in ZF the notion of $H_\kappa$ breaks down, and it is not clear what would be the appropriate definition or whether it will be useful in this situation (see \cite{jeon2025} for details).
	\begin{fact}[Magidor]\label{fact:magidor}
		There is a sentence $\Phi \in \cL^2$, called \emph{Magidor's $\Phi$}, such that $(M,E) \models \Phi$ if and only if $(M,E) \cong (V_\alpha, \in)$ for some limit ordinal $\alpha$.
	\end{fact}
	It is easy to adapt the construction to get a sentence axiomatising the class of structures isomorphic to some $V_\alpha$, irrespective whether $\alpha$ is a limit ordinal (see, e.g., \cite[Lemma 1.2.4]{osinskiPhD}). Both constructions work in ZF.

	\section{Critical cardinals}\label{sec:critical}
	\begin{theorem}\label{thm:critical_chain_compact}
		Let $\kappa$ be a cardinal. Then $\kappa$ is fully critical if and only if $\cL_{\kappa \omega}(\WF)$\todo{AK: We should introduce $\WF$. JO: Added definitions of logics in \emph{Definitions}.} is $\kappa$-chain compact.
		\begin{proof}
			Assume $\kappa$ is fully critical and $T = \bigcup_{\alpha < \kappa} T_\alpha$ is an increasing union of satisfiable theories. Let $\beta$ be large enough such that $T \in V_\beta$ and contains a model for every $T_\alpha$. Because $V_\beta$ is correct about $\cL_{\kappa \omega}(\WF)$-satisfaction, $V_\beta$ recognises that $T$ can be written as this increasing union of satisfiable theories. Take $j: V_\beta \to M$ with $\crit(j) = \kappa$. By elementarity, in $M$, $j(T) = \bigcup_{\alpha < j(\kappa)} T_\alpha^*$ is an increasing union for some satisfiable theories $T_\alpha^* \subseteq \cL_{j(\kappa) \omega}(\WF)$. Note that $j``T = \bigcup_{\alpha < \kappa} j``T_\alpha \subseteq \bigcup_{\alpha < \kappa} j(T_\alpha) \subseteq T_\kappa^*$ and that if $\varphi \in \cL_{\kappa \omega}(\WF)$, then $j(\varphi) \in \cL_{\kappa \omega}(\WF)$, so $j``T$ is really an $\cL_{\kappa \omega}(\WF)$-theory. \todo{HD: We should say a word as to why this is not just $\cL_{j(\kappa)\omega}(\WF)$. JO: Is this explicit enough?} Furthermore, $j(\varphi)$  and $\varphi$ are equivalent up to renaming. Now $M$ has a model $A$ of $T_\kappa^*$. Because $M$ is transitive, it is correct about well-foundedness and thus also correct about $\cL_{\kappa \omega}(\WF)$-satisfaction, so $A$ is really a model of the $\cL_{\kappa \omega}(\WF)$-theory $j``T$ contained in $T_\kappa^*$. Now $A$ can be renamed to a model of $T$.

			\medskip

			For the other direction, let $\beta > \kappa$. Consider \todo{HD: We should explain the notation ElDiag, as it might not be obvious to everyone and is not trivial to search. JO: Enough context?}
			\[
			T = \text{ElDiag}_{\cL_{\kappa \omega}}(V_\beta, \in) \cup \{\WF x y (x \in y) \} \cup \{c_i < c \wedge c < c_\kappa \colon i < \kappa \},
			\]
			where $\text{ElDiag}_{\cL_{\kappa \omega}}(V_\beta, \in)$ is the elementary diagram of $(V_\beta, \in)$ in the logic $\cL_{\kappa \omega}$, where $c_x$ denotes the constant symbol for $x$, and $c$ is a new constant symbol. Write
			\[
			T = \bigcup_{\alpha < \kappa}\left( \text{ElDiag}_{\cL_{\kappa \omega}}(V_\beta, \in) \cup \{\WF x y (x \in y) \} \cup \{c_i < c \wedge c < c_\kappa \colon i <  \alpha\}\right).
			\]
			Then $T_\alpha$ is satisfiable by $A = (V_\beta, \in, c_x^A, c^A)_{x \in V_\beta}$ where $c_x^A = x$ and $c^A = \alpha$. So $T$ has a model $M$. By usage of $\WF$, $M$ is well-founded and so without loss of generality transitive. Because $M$ satisfies $V_\beta$'s elementary diagram, we get an elementary $j: V_\beta \to M$ by $x \mapsto c_x^M$. Because we have included definitions of the ordinals below $\kappa$ in $T$ by usage of $\cL_{\kappa \omega}$, they are all fixed by $j$. Finally, $T$ forces $c^M$ to have order type at least $\kappa$ and $c^M < c_\kappa^M$, so we get $j(\kappa) = c_\kappa^M > \kappa$. Therefore, $\crit(j) = \kappa$.
		\end{proof}
	\end{theorem}
	In ZFC, one can show:
	\begin{fact}[ZFC]\label{fact:measurable_chain_compact}
		Let $\kappa$ be a cardinal. Then $\kappa$ is measurable if and only if $\cL_{\kappa \kappa}$ is $\kappa$-chain compact.
	\end{fact}
	The backward direction of Fact \ref{fact:measurable_chain_compact}'s proof works like the backward direction of Theorem \ref{thm:critical_chain_compact} exploiting that assuming $\DC$,\footnote{Recall that $\DC$ is equivalent to the statement that a relation is well-founded if and only if it does not contain any infinite decreasing chain.} $\cL_{\kappa \kappa}$ can define well-foundedness.
	\begin{question}
		How much choice is needed to show that if $\cL_{\kappa \kappa}$ is $\kappa$-chain compact, then $\kappa$ is fully critical? Is $\ZF + \neg \DC + ``\cL_{\omega_1 \omega_1}$ cannot define well-foundedness" consistent relative to some appropriate theory? Is $\ZF + \neg \DC + ``\cL_{\kappa \kappa}$ is $\kappa$-chain compact but $\kappa$ is not critical" consistent relative to some appropriate theory?
	\end{question}
	The forward direction of the proof of Fact \ref{fact:measurable_chain_compact} uses that if $\kappa$ is measurable, then the ultrapower $M_U$ of $V$ (or of a suitable $V_\beta$) by a $\kappa$-complete ultrafilter $U$ over $\kappa$ is closed under $\kappa$-sequences (this is used to show that $M_U$ is correct about $\cL_{\kappa \kappa}$-satisfaction, while for $\cL_{\kappa \omega}$-satisfaction, transitivity is enough). However, as was shown in \cite{karagilayuan2026}, it is possible that $\kappa$ is fully critical, but no ultrapower map is elementary, and no elementary target model is closed under $\kappa$-sequences.
	\begin{question}
		If $\kappa$ is fully critical, is $\cL_{\kappa \kappa}(\WF)$ also $\kappa$-chain compact?
	\end{question}

	\section{Extendibility}\label{sec:extendible}
	The equivalence between (1) and (2) of the following fact is a classical result by Magidor \cite{mag1971}. Using that extendible and weakly extendible cardinals are equivalent in ZFC (see the discussion after Proposition \ref{prop:weakly_ext}), one can easily adapt Magidor's argument to also show the equivalence to (3).
	\begin{fact}[ZFC]
		The following are equivalent for a cardinal $\kappa$:
		\begin{enumerate}
			\item[(1)] $\kappa$ is extendible.
			\item[(2)] $\cL^2_{\kappa \kappa}$ is $\kappa$-compact.
			\item[(3)] $\cL^2_{\kappa \kappa}$ is $\kappa$-chain compact.
		\end{enumerate}
		Moreover, the smallest extendible cardinal, if it exists, is exactly the smallest cardinal such that $\cL^2$ is $\kappa$-compact, and the smallest cardinal such that $\cL^2$ is $\kappa$-chain compact.
	\end{fact}
	The same is true when replacing $\cL^2_{\kappa \kappa}$ by $\cL^2_{\kappa \omega}$. The equivalence of (1) and (2) goes through in ZF:
	\begin{proposition}[ZF]\label{prop:extendible_compact}
		Let $\kappa$ be a cardinal. Then $\kappa$ is extendible if and only if $\cL^2_{\kappa \kappa}$ is $\kappa$-compact. Moreover, $\kappa$ is the smallest extendible if and only if $\kappa$ is the smallest cardinal such that $\cL^2$ is $\kappa$-compact.
		\begin{proof}
                  Assume $\kappa$ is extendible and $T\subseteq \cL^2_{\kappa \kappa}$ is ${<}\kappa$-satisfiable. Let $\alpha$ be some limit ordinal large enough such that $T \in V_\alpha$, for all $T_0 \subseteq T$ with $\aleph^*(T_0) \leq \kappa$ there is a model in $V_\alpha$, and $\aleph^*(T)<\alpha$. Note that $V_\alpha$ is correct about $\cL^2_{\kappa \kappa}$-satisfaction because for each $x \in V_\alpha$, it contains $\mathcal P(x)$ and every $f: \kappa \to \mathcal P(x)$. In particular, $V_\alpha$ recognises that $T$ is ${<} \kappa$-satisfiable as witnessed by the models it contains. Take $j: V_\alpha \to V_\beta$ with $\crit(j) = \kappa$ and $j(\kappa) > \alpha$. By elementarity, in $V_\beta$, $j(T)$ is ${<}j(\kappa)$-satisfiable. 
                  As we assumed that $\aleph^*(T)<\alpha$, and $\alpha<j(\kappa)$, we have that $\aleph^*(j``T)<j(\kappa)$. Thus, $V_\beta$ has a model $B$ of $j``T \subseteq j(T)$. Because $\crit(j) = \kappa$, $j``T$ is an $\cL^2_{\kappa \kappa}$-theory and is equivalent to $T$ up to renaming. Similar to $V_\alpha$, $V_\beta$ is correct about $\cL^2_{\kappa \kappa}$-satisfaction so $B$ really is a model of $j``T$ and can thus be renamed to a model of $T$.

			\medskip

			For the other direction, let $\alpha > \kappa$ be a cardinal. We seek an elementary $j: V_\alpha \to V_\beta$ with $\crit(j) = \kappa$ and $j(\kappa) > \alpha$. Consider
			\[
			T = \text{ElDiag}_{\cL_{\kappa \omega}}(V_{\alpha + 1}, \in) \cup \{\Phi\} \cup \{c_i \in d \wedge |d| < c_\kappa \colon i < \alpha \},
			\]
			where the $d$ is a new constant symbol. If $T$ has a model $M$, then $x \mapsto c_x^M$ gives an elementary embedding $j: V_{\alpha+1} \to M$. Because of Magidor's $\Phi$,\todo{AK: I thought Magidor's Phi was defined for limit ordinals. We should probably say something about how it implies the definition for successors as well. JO: I had added a discussion of this in the \emph{Definitions} section. Should we be more precise throughout in differentiating between the original $\Phi$ and some version that also works in the successor cases?} we can without loss of generality assume that $M = V_{\beta + 1}$ for some $\beta$. In particular, $j$ restricts to an elementary $j \upharpoonright V_\alpha: V_\alpha \to V_\beta$. By $T$, $\kappa < \alpha \leq |d^M| < c_\kappa^M = j(\kappa)$. Because every ordinal below $\kappa$ is fixed by $j$ we get that $\crit(j) = \kappa$. To see that $T$ has a model, let $T_0 \subseteq T$ such that $\aleph^*(T_0) \leq \kappa$. Then $T_0$ does not surject onto $\kappa$. Note that the set $X = \{i \in \alpha \colon ``c_i \in d \wedge |d| < c_\kappa" \in T_0\}$ then also does not surject onto $\kappa$. Because $X$ is naturally well-ordered as a subset of $\alpha$ it thus has an order type $\gamma < \kappa$. In particular, there is a bijection $X \to \gamma < \kappa$ in $V_{\alpha + 1}$. Then letting $d^A = X$ and $c_x^A = x$ gives us a model $A = (V_{\alpha + 1}, \in, c_x^A, d^A)_{x \in V_{\alpha + 1}}$ of $T_0$.

			\medskip

			For the \emph{moreover} part, the above shows that if $\kappa$ is the smallest extendible, then $\cL^2$ is $\kappa$-compact. So it is sufficient to show that if $\cL^2$ is $\kappa$-compact, then there is some extendible $\lambda \leq \kappa$. For this, notice that dropping infinitary logic from the above proof results in elementary embeddings $j: V_\alpha \to V_\beta$ with $\crit(j) \leq \kappa$ for any $\alpha > \kappa$. Because there is a proper class of $\alpha > \kappa$ but only $\kappa$ many possible values of the critical points of these embeddings, we then get a single $\lambda \leq \kappa$ that is the critical point of elementary $j: V_\alpha \to V_\beta$ for unboundedly many $\alpha$. Then $\lambda \leq \kappa$ is extendible.\todo{AK: We are trying to argue for $\kappa$. JO: Like this should be sufficient?}
		\end{proof}
	\end{proposition}

	\begin{proposition}\label{prop:weakly_ext}
		Let $\kappa$ be a cardinal. Then $\kappa$ is weakly extendible if and only if $\cL^2_{\kappa \kappa}$ is $\kappa$-chain compact. Moreover, $\kappa$ is the smallest weakly extendible if and only if $\kappa$ is the smallest cardinal such that $\cL^2$ is $\kappa$-chain compact.
		\begin{proof}
			The proof is essentially the same as that of Theorem \ref{thm:critical_chain_compact}, using that rank initial segments compute $\cL^2_{\kappa \kappa}$-satisfaction correctly. Suppose $\kappa$ is weakly extendible and $T = \bigcup_{\alpha < \kappa} T_\alpha \subseteq \cL^2_{\kappa \kappa}$ is an increasing union of satisfiable theories. Let $\beta$ be large enough such that $T \in V_\beta$ and contains a model of every $T_\alpha$. Because $V_\beta$ is correct about $\cL_{\kappa \kappa}^2$-satisfaction, $V_\beta$ then recognises that $T$ can be written as this increasing union of satisfiable theories. Take $j: V_\beta \to V_\gamma$ with $\crit(j) = \kappa$. By elementarity, in $V_\gamma$, $j(T) = \bigcup_{\alpha < j(\kappa)} T_\alpha^*$ is an increasing union for some satisfiable theories $T_\alpha^*$. Note that $j``T \subseteq T_\kappa^*$ and that if $\varphi \in \cL_{\kappa \kappa}^2$, then $j(\varphi) \in \cL_{\kappa \kappa}^2$ and is equivalent to $\varphi$ up to renaming. Further, $V_\gamma$ has a model $A$ of $T_\kappa^*$. Now $V_\gamma$ is also correct about $\cL_{\kappa \kappa}^2$-satisfaction, $A$ is really a model of $j``T\subseteq T_\kappa^*$. Now $A$ can be renamed to a model of $T$.

			\medskip

			For the other direction, let $\beta > \kappa$. Consider
			\[
			T = \text{ElDiag}_{\cL_{\kappa \omega}}(V_\beta, \in) \cup \{\Phi \} \cup \{c_i < c \wedge c < c_\kappa \colon i < \kappa \},
			\]
			where $c$ is a new constant symbol. Write
			\[
			T = \bigcup_{\alpha < \kappa} \text{ElDiag}_{\cL_{\kappa \omega}}(V_\beta, \in) \cup \{\Phi\} \cup \{c_i < c \wedge c < c_\kappa \colon i <  \alpha\}.
			\]
			Then $T_\alpha$ is satisfiable by $A = (V_\beta, \in, c_x^A, c^A)_{x \in V_\beta}$ where $c_x^A = x$ and $c^A = \alpha$. So $T$ has a model $M$. By usage of Magidor's $\Phi$, $M$ can be assumed to be some $V_\gamma$. Because $M$ satisfies $V_\beta$'s elementary diagram, we get an elementary $j: V_\beta \to M = V_\gamma$ by $x \mapsto c_x^M$. Because we have included definitions of the ordinals below $\kappa$ in $T$ by usage of $\cL_{\kappa \omega}$, they are all fixed by $j$. Finally, $T$ forces $c^M$ to have order type at least $\kappa$ and $c^M < c_\kappa^M$, so we get $j(\kappa) = c_\kappa^M > \kappa$. Therefore, $\crit(j) = \kappa$.

			\medskip

			The \emph{moreover} part is analogous to that of the previous proposition.
		\end{proof}
	\end{proposition}
	Again, in both of the above results we may replace $\cL^2_{\kappa \kappa}$ by $\cL^2_{\kappa \omega}$.

	It is well known that in ZFC, weak extendibility and extendibility are equivalent. The usual proof (see \cite[Proposition 23.15]{kan}) uses the Kunen Inconsistency, so is not known to be available in ZF. To our best knowledge, it is unknown whether the two notions can be separated in ZF alone. The following question is equivalent to this problem:
	\begin{question}\label{question:SOL_compact_chain_compact}
		Is the following consistent relative to some appropriate theory: $\ZF + $ ``$\cL^2$ is $\kappa$-chain compact for some $\kappa$ but not $\lambda$-compact for any $\lambda$"?
	\end{question}

	\emph{Vopěnka's Principle} (VP) is the axiom schema stating for every (definable with parameters) class $\mathcal K$ of structures in a joint vocabulary, that there are distinct $A,B \in \mathcal K$ with an elementary $j: A \to B$. In ZFC, there is a tight connection between VP and model theory of strong logics.
	\begin{fact}[ZFC; Makowsky \cite{mak1985}]\label{fact:makowsky}
		VP is equivalent to the axiom schema: ``For every logic $\cL$ there is a $\kappa$ such that $\cL$ is $\kappa$-compact".
	\end{fact}
	Further, in ZFC the existence of extendible cardinals is implied by VP. Mohammd showed that in ZF, this connection is dissolved.
	\begin{fact}[Mohammd \cite{mohammd2026berkeley}]\label{fact:mohammd}
		The following theories are equiconsistent:
		\begin{enumerate}
			\item[(1)]  ZF + VP + ``there is no extendible cardinal".
			\item[(2)] ZF + ``there are unboundedly many rank-Berkeley cardinals".
		\end{enumerate}
	\end{fact}
	Thus, the connection between VP and compactness cardinals of logics is severed in ZF.
	\begin{corollary}
		The following theories are equiconsistent:
		\begin{enumerate}
			\item[(1)]  ZF + VP + ``$\cL^2$ is not $\kappa$-compact for any $\kappa$".
			\item[(2)] ZF + ``there are unboundedly many rank-Berkeley cardinals".
		\end{enumerate}
		\begin{proof}
			Follows directly from Proposition \ref{prop:extendible_compact} and Fact \ref{fact:mohammd}.
		\end{proof}
	\end{corollary}
	For ordinals $\alpha$ and $\beta$ and a vocabulary with a designated unary relation symbol $P$, we say that a $\tau$-structure $A$ has \emph{rank-type} $(\alpha, \beta)$ if $\rk(A) = \alpha$ and $\rk(P^A) = \beta$. We say that $\cL$ is \emph{$\kappa$-chain compact for rank-type $(\alpha,\beta)$} if for every theory $T \subseteq \cL$ which can be written as an increasing union $T = \bigcup_{i < \kappa} T_i$, if every $T_i$ has a model of rank type $(\alpha, \beta)$,\todo{AK: This lines has too many $\alpha$s. JO: fixed.} then also $T$ has a model of rank type $(\alpha, \beta)$. This notion was introduced by Osinski in \cite{osinski2026compactness}. He showed:
	\begin{fact}[ZF; \cite{osinski2026compactness}]\label{fact:osinski}
		There is a rank-Berkeley cardinal if and only if there is a cardinal $\lambda$ such that for all $\zeta > \lambda$ there is a $\kappa < \lambda$ such that $\cL^2$ is $\kappa$-chain compact for rank-type $(\zeta, \lambda)$.
	\end{fact}
	The proof of Mohammd's result \ref{fact:mohammd} shows that assuming consistency of either theory mentioned in Fact \ref{fact:mohammd}, then there is a model of ZF +  VP +  + ``there is no extendible cardinal" + ``there is a rank-Berkeley cardinal" . Combining this with Proposition \ref{prop:extendible_compact} and Fact \ref{fact:osinski}, we get:
	\begin{corollary}
		The following theories are equiconsistent:
		\begin{enumerate}
			\item[(1)]  ZF + VP + ``$\cL^2$ is not $\kappa$-compact for any $\kappa$" + ``there is a cardinal $\lambda$ such that for all $\zeta > \lambda$ there is a $\kappa < \lambda$ such that $\cL^2$ is $\kappa$-chain compact for rank-type $(\zeta, \lambda)$".
			\item[(2)] ZF + ``there are unboundedly many rank-Berkeley cardinals".
		\end{enumerate}
	\end{corollary}
	So while we do not know the answer to Question \ref{question:SOL_compact_chain_compact}, the above establishes a configuration where $\cL^2$ is not $\kappa$-compact for any $\kappa$ but there is a $\kappa$ such that $\cL^2$ is $\kappa$-chain compact for specific rank-types.
	\section{Strong cardinals}\label{sec:strong}
	If $\tau$ and $\sigma$ are vocabularies with a renaming $f: \tau \to \sigma$ and $T \subseteq \cL[\tau]$ is a theory, a \emph{copy} of $T$ is a theory $T^* \subseteq \cL[\sigma]$ for which there is a bijection $g: T \to T^*$ such that $\varphi$ and $g(\varphi)$ are equivalent up to renaming for every $\varphi \in T$.

	Given $T \subseteq \cL[\tau]$ a \emph{weak $\cL$-Henkin model} of $T$ is a pair $(M,A)$ where $M$ is a transitive set and $A$ is a structure such that for some copy $T^*$ of $T$ and every $\varphi \in T^*$:
	\[
	M \models ``A \models_\cL \varphi".
	\]
	The idea of a Henkin model for a general logic is due to \cite{boney2024model}. The concrete definition used here is from \cite{osinski2024Henkin}.

	Fix a finite fragment $\ZF^*$ of $\ZF$ which proves the basic properties of Magidor's $\Phi$, i.e., Fact \ref{fact:magidor}.

	What is the right definition of a strong cardinal for our context? We say that $\kappa$ is \emph{strongly critical} if for every $\alpha > \kappa$ there is an elementary $j: V_\alpha \to M$ with $M$ transitive,  $V_\alpha \subseteq M$, $\crit(j) = \kappa$, and $j(\kappa) > \alpha$. It is \emph{quasi strongly critical} if for every $\alpha > \kappa$ there is an elementary  $j : V_\alpha\to M$ with $M$ transitive, $V_\alpha\subseteq M$, and $\crit(j)=\kappa$. That is, $M$ is a top-extension of $V_\alpha$.\footnote{A proper and non-trivial subset of the authors suggested---independently---``weakly strong'' to follow the ``weakly extendible'' terminology. This, however, was vetoed by the remaining and more responsible author.}

	In ZFC, a theorem of Boney \cite{bon2020} can be recast with the above terminology about weak Henkin models in the following way.
	\begin{fact}[ZFC]
		The following are equivalent for a cardinal $\kappa$.
		\begin{enumerate}
			\item[(1)] $\kappa$ is strong.
			\item[(2)] For every $\lambda$ and every theory $T \subseteq \cL^2_{\kappa \omega}$ that can be written as an increasing union $T = \bigcup_{\alpha < \kappa} T_\alpha$ of theories $T_\alpha$ which each have a model $A$ of size $|A| \geq \kappa$, there is a weak $\cL^2_{\kappa \omega}$-Henkin model $(M,B)$ of $T$ such that $|B| \geq \lambda$, $M \models \ZF^*$, and $V_\lambda \subseteq M$.
		\end{enumerate}
	\end{fact}
	In ZF, a strongly critical cardinal is sufficient to give a ZF-analogue of (2) we call $(\ast)$. In turn, $(\ast)$ implies the existence of a quasi strongly critical cardinal.
	\begin{proposition}
		Let $\kappa$ be strongly critical. Then $(\ast$) for every $\lambda$ and every theory $T \subseteq \cL^2_{\kappa \omega}$ that can be written as an increasing union $T = \bigcup_{\alpha < \kappa} T_\alpha$ of theories $T_\alpha$ which each have a model $A$ with $\aleph^*(A) \geq \kappa$, there is a weak $\cL^2_{\kappa \omega}$-Henkin model $(M,B)$ of $T$ such that $\aleph^*(B) \geq \lambda$, $M \models \ZF^*$, and $V_\lambda \subseteq M$.
		\begin{proof}
			Let $\kappa$ be strongly critical and suppose we have a setup for $T$ as in the conclusion. Fix an ordinal $\lambda$. Take $\beta > \lambda$ such that $V_\beta$ satisfies $\ZF^*$, contains $T$, and witnesses that all $T_\alpha$ have models $A$ with $\aleph^*(A) \geq \kappa$. Let $j: V_\beta \to M$ with $\crit(j) = \kappa$, $j(\kappa) > \beta$, and $V_\beta \subseteq M$. Notice that $M$ satisfies $\ZF^*$ by elementarity and that $V_\lambda \subseteq V_\beta \subseteq M$. Now $j(T) = \bigcup_{\alpha < j(\kappa)} T_\alpha*$ for some theories $T_\alpha^*$ which $M$ believes to be satisfiable by a model $A$ with $\aleph^*(A) \geq j(\kappa) > \beta > \lambda$. Also $j``T$ is a copy of $T$ and $j``T \subseteq T_\kappa^*$. Because $\kappa < j(\kappa)$, thus there is some $B \in M$ with $M \models ``B \models \varphi"$ for every $\varphi \in T_\kappa^* \supseteq j``T$ and $(\aleph^*(B))^M \geq j(\kappa) > \beta > \lambda$, i.e., $M$ has a surjection $B \to \lambda$. But then $\aleph^*(B) \geq \lambda$ holds in $V$, and so $(M,B)$ is a weak $\cL^2_{\kappa \omega}$-Henkin model of $T$ as desired.
		\end{proof}
	\end{proposition}
	\begin{proposition}
			If $\kappa$ fulfils $(\ast)$ of the previous proposition, then $\kappa$ is quasi strongly critical.
			\begin{proof}

			Assume $(\ast)$ and let $\beta > \kappa$. We seek a $j: V_\beta \to M$ with $\crit(j) = \kappa$ and $V_\beta \subseteq M$. Consider
			\[
			T = \text{ElDiag}_{\mathcal L_{\kappa \omega}} (V_{\beta},\in) \cup \{\Phi \} \cup \{c_i < c \wedge c < c_\kappa \colon i < \kappa\}.
			\]
			This can be written as an increasing union $T = \bigcup_{\alpha < \kappa} T_\alpha$ where $T_\alpha$ contains those ``$c_i < c \wedge c < c_\kappa$" where $i < \alpha$. Then letting $c^A = \alpha$ gives an expansion of $V_\beta$ satisfying $T_\alpha$. Also $\aleph^*(V_\beta) \geq \beta > \kappa$. Take $\lambda$ such that there is no surjection $V_\beta \to \lambda$. We then get a weak $\cL^2_{\kappa \omega}$-Henkin model $(N, B)$ of $T$ such that $\aleph^*(B) \geq \lambda$, $N \models \ZF^*$, and $V_\lambda \subseteq N$. Now $N$ believes that $B$ satisfies Magidor's $\Phi$, so $B = (V_\gamma)^N$ for some $N$. From the outside we see that $B$ satisfies $\text{ElDiag}_{\mathcal L_{\kappa \omega}}(V_\beta, \in)$ so we can compute an elementary $j: V_\beta \to B$. The theory $T$ implies that $\crit(j) = \kappa$. We have $\aleph^*(B) \geq \lambda$ so there is a surjection $(V_\gamma)^N = B \to \lambda$. Because $V_\gamma^N \subseteq V_\gamma$ and since there is no surjection $V_\beta \to \lambda$, this means that $\gamma > \beta$. Because $V_\lambda \subseteq N$ and also $\lambda > \beta$, this implies that $V_\beta \subseteq (V_\gamma)^N = B$. To summarise, we have $j: V_\beta \to B$ such that $\crit(j) = \kappa$ and $V_\beta \subseteq B$.
        \end{proof}
    \end{proposition}
    \begin{question}
    	Is $(\ast)$ equivalent to either $\kappa$ is strongly critical, or to $\kappa$ is quasi strongly critical, or to neither of the two?
    \end{question}
    \begin{question}
    	Is the following consistent relative to some appropriate theory: ZF + ``there is a cardinal which is quasi strongly critical but not strongly critical"?
    \end{question}

	\section{Some more questions on sort logics}\label{sec:open_questions}
	Let $C^{(n)}$ denote that club class of ordinals $\alpha$ such that $V_\alpha \prec_{\Sigma_n} V$. For many large cardinals, Bagaria \cite{bag2012} introduced a $C^{(n)}$-version which often are canonical strengthenings of the cardinals in question. For instance, a cardinal $\kappa$ is called \emph{$C^{(n)}$-extendible} if for every $\alpha > \kappa$ in $C^{(n)}$ there is some $\beta \in C^{(n)}$ and an elementary $j: V_\alpha \to V_\beta$ with $\crit(j) = \kappa$ and $j(\kappa) > \alpha$. The $C^{(n)}$-extendible cardinals can be used to generalise results for $\cL^2$ to the more powerful \emph{sort logics}. Sort logics are extensions of second-order logic introduced by Väänänen. They are indexed by natural numbers $n$ and form a hierarchy of logics $\sln$ rising in strength with rising $n$. Versions allowing infinite disjunctions and conjunctions are similarly denoted by $\sln_{\kappa \omega}$. Then results about second-order logic often generalise to sort logics; for instance:
	\begin{fact}[ZFC; Boney \cite{bon2020}]\label{fact:SLCn}
		A cardinal $\kappa$ is $C^{(n)}$-extendible if and only if $\sln_{\kappa \omega}$ is $\kappa$-compact.
	\end{fact}
	Properties of sort logic conveniently allow to derive results for all logics, using the following fact, essentially due to Väänänen \cite{vää2014} (see \cite[Section 1.2.4]{osinskiPhD} for an explicit proof). Intuitively, it says that everything expressible in some logic is expressible in some level of sort logic.
	\begin{fact}[ZFC]\label{fact:SL}
	Let $\cL$ be a logic. Then for some natural number $n$ and some cardinal $\kappa$, $\cL$ is bounded in expressive strength by $\sln_{\kappa \omega}$, i.e.,  for every vocabulary $\tau$ and every $\varphi \in \cL[\tau]$ there is some equivalent $\psi \in \sln_{\kappa \omega}[\tau]$ with the property that for every $\tau$-structure $A$:
	\[
	A \models \varphi \text{ if and only if } \sln_{\kappa \omega} \models \psi.
	\]
\end{fact}
	To illustrate how sort logics can be used we reiterate the following argument. Consider Makowsky's theorem Fact \ref{fact:makowsky}. Note that one of its directions can be derived by observing that if VP holds, then by \cite{bag2012} for every $n$ there is a proper class of $C^{(n)}$-extendible cardinals. Now if $\cL$ is a logic, take a natural number $n$ and a cardinal $\kappa$ such that $\cL \leq \sln_{\kappa\omega}$, and a $C^{(n)}$-extendible cardinal $\lambda > \kappa$. Then $\sln_{\lambda \omega}$ is $\lambda$-compact, so $\cL \leq \sln_{\kappa \omega} \leq \sln_{\lambda \omega}$ is also $\lambda$-compact.

	Fact \ref{fact:SL} follows from the following fact. Again, this is due to Väänänen \cite{vää2014} (see \cite[Section 1.2.4]{osinskiPhD} for a detailed proof).
	\begin{fact}[ZFC]\label{fact:SL2}
		Let $\mathcal K$ be a class of structures in a fixed vocabulary $\tau$ such that $\mathcal K$ is closed under isomorphism. Then there is some natural number $n$ some cardinal $\kappa$ and some $\varphi \in \sln_{\kappa \omega}[\tau]$
	\end{fact}

	We do not know whether (suitable analogues of) the Facts \ref{fact:SL} and \ref{fact:SL2} hold in ZF. To prove this, as a first modification one has to change to an infinitary extension $(\sln_{\kappa \omega})^*$ of $\sln$ such that for any possible parameter $x$, for some cardinal $\kappa$ the logic $(\sln_{\kappa \omega})^*$ can define $x$. In ZFC, the logic $\cL_{\kappa \omega}$ can define all $x \in H_\kappa$ so it is sufficient to consider $\sln_{\kappa \omega}$. But in ZF, the non-wellorderable sets may not be defined by any level of $\cL_{\kappa \omega}$. This problem can be mitigated though by using $\sln_{V_\kappa}$ which allows quantification over all sets of formulas which are in bijection to some member of $V_\kappa$. The more serious issue is the following: The proofs of Facts \ref{fact:SL} and \ref{fact:SL2} involve that $\sln$ can define the class of models isomorphic to some $V_\alpha$ where $\alpha \in C^{(n)}$. But already for $C^{(1)}$, this seems unclear. In ZFC, one can use the fact that $C^{(1)}$ consists precisely of the $\beth$-fixed points, which is expressible in $\cL^{\text{s},1}$. In ZF, the connection between $C^{(1)}$ and $\beth$-fixed points breaks down. We thus ask:
	\begin{question}\label{question:sort_logic}
		Assume ZF. Do Facts \ref{fact:SL} and \ref{fact:SL2} hold when substituting $\sln_{\kappa \omega}$ for $\sln_{V_\kappa}$?
	\end{question}
	\begin{conjecture}
		If the answer to Question \ref{question:sort_logic} is \emph{yes}, then Fact \ref{fact:SLCn} holds in ZF when substituting $\sln_{\kappa \omega}$ for $\sln_{V_\kappa}$.
	\end{conjecture}

        \subsection*{AI Declaration}
        AI was not used in the process of research, writing, or proofreading this manuscript. The authors would like to apologise in advance (at the end of the paper) for any misprints.

\end{document}